\documentclass[12pt]{article}
\usepackage[utf8]{inputenc}
\usepackage[english]{babel}
\usepackage{amsmath,amssymb,amsthm,latexsym,amscd}

\newtheorem{lemma}{Lemma}
\newtheorem{theorem}{Theorem}
\newtheorem{definition}{Definition}
\newtheorem{corollary}{Corollary}
\newtheorem{proposition}{Proposition}

\title{On Some Pseudofinite Abelian Groups\footnote{
		\newline\indent \ \ \ The research was supported by the Science Committee of the MSHE RK (Grant No. AP26194247). } }
\author{Zhebey G. Fazyl\footnote{PhD Student of Department of Fundamental Mathematics, L.N. Gumilyov Eurasian \linebreak National University,  2 Satbaev st., Astana, 10000,  Kazakhstan;  \underline{fzhebey@gmail.com};}, Yerzhan R. Baisalov\footnote{Department of Cryptology, L.N. Gumilyov Eurasian
		National University, Qajymuqan 13, Astana, 010000, Aqmola,
		Kazakhstan. \underline{baisalov$\_$yer@enu.kz}},
	\\	Nurlan D. Markhabatov\footnote{Department of Cryptology, L.N. Gumilyov Eurasian
		National University, Qajymuqan 13, Astana, 010000, Aqmola,
		Kazakhstan. \underline{markhabatov@gmail.com}
}}
\date{}

\begin{document}
	\maketitle
	
	\begin{abstract}
		We study two types of pseudofinite abelian groups constructed by using direct sum and direct product. Their Szmielew invariants are calculated, and their elementary equivalence is demonstrated using these invariants. Their structural properties, including elementary embeddability, are examined.
		
	\end{abstract}
	
\section{Introduction}\label{sec1}

In the work of J. Ax \cite{ax} the concept of pseudofiniteness was first defined. The ground works obtained to date for pseudofinite structures directly depend on the results of J. Ax.
The definition of pseudofiniteness is the following.

\smallskip
\begin{definition} \cite{ax} An infinite structure $\mathcal{M}$ of a fixed language $L$ is {\it pseudofinite} if for all $L$-sentences $\varphi$, $\mathcal{M}\models \varphi$ implies
	that there is a finite $\mathcal{M}_0$ such that $\mathcal{M}_0\models \varphi$. The theory $ T = Th (\mathcal{M}) $ of a pseudofinite structure $\mathcal{M}$ is called {\it pseudofinite}. \end{definition}

Many beautiful theorems in model theory of the 1950-60s were proved using the ultraproducts. Set theorists love ultraproducts since they give rise to elementary embeddings, a staple of large cardinal theory. 
J. Ax in \cite{ax} connect the notion of pseudofiniteness and the
construction of ultraproducts.

\begin{definition} \cite{at} Let $\mathcal{T}$ be a family of theories and $T$ be a theory such that $T\notin \mathcal{T}$. The theory $T$ is said to be {\it $\mathcal{T}$-approximated,} or  {\it approximated by the family $\mathcal{T}$}, or a {\it pseudo-$\mathcal{T}$-theory,} if for any formula $\varphi \in T$ there exists $T_{\varphi}\in \mathcal{T}$ for which $\varphi \in T_\varphi$. \end{definition}

If a theory $T$ is $\mathcal{T}$-approximated, then $\mathcal{T}$ is said to be an \textit{ approximating family} for $T$, and theories $T_{\varphi}\in \mathcal{T}$, where $\varphi\in T$, are said to be \textit{approximations} for $T$.

\begin{definition} \cite{klm} Let $\Sigma$ be a countable signature and let $\mathcal{M}$ be a countable $\omega$-categorical $\Sigma$-structure. $\Sigma$-structure $\mathcal{M}$ (or $Th(\mathcal{M})$) is said to be {\em smoothly approximable} 
	if there is an ascending chain of finite substructures $\mathcal{M}_0 \subseteq \mathcal{M}_1 \subseteq \ldots \subseteq \mathcal{M}$ such that $\bigcup_{i\in \omega} \mathcal{M}_i = \mathcal{M}$ and for every $i$, and for every $\bar{a},\bar{b}\in \mathcal{M}_i$ if $tp_{\mathcal{M}} (\bar{a}) = tp_{\mathcal{M}} (\bar{b})$, then there is an
	automorphism $\sigma$ of $M$ such that $\sigma(\bar{a}) =\bar{b}$ and $\sigma(\mathcal{M}_i ) = \mathcal{M}_i$, or equivalently,  if it is the union of an $\omega$-chain of finitely homogeneous substructures; or equivalently,  if any sentence in $Th(\mathcal{M})$ is true in some finitely homogeneous substructure of	$\mathcal{M}$. \end{definition}

It is noted that the concept of ''a finitely homogeneous substructure'' does not mean that the substructure is homogeneous.

\begin{definition}
	Let $\mathcal{M}$ be a countable $\omega$-categorical
	$\Sigma$-structure. A finite substructure
	$\mathcal{N}\subseteq\mathcal{M}$ is called
	\emph{finitely homogeneous in $\mathcal{M}$} if, for every
	$n\geq 1$ and all tuples $\bar{a},\bar{b}\in N^n$ satisfying
	$
	\operatorname{tp}_{\mathcal{M}}(\bar{a})
	=
	\operatorname{tp}_{\mathcal{M}}(\bar{b}),
	$
	there exists an automorphism
	$\sigma\in\operatorname{Aut}(\mathcal{M})$ such that
	$
	\sigma(\bar{a})=\bar{b}
	\quad\text{and}\quad
	\sigma(N)=N.
	$
	Here the types are taken over the empty set in $\mathcal{M}$.
\end{definition}

Smoothly approximated structures were first examined in generality in \cite{klm}, subsequently in \cite{MD}. The model theory of smoothly approximable structures has been developed very much further by G. Cherlin and E. Hrushovski \cite{gchr2003}.

A. Lachlan introduced the concept of \textit{smoothly approximable} structures to change the direction of analysis from finite to infinite, that is, to classify large finite structures that appear to be \textit{smooth approximations} to an infinite limit.

When proving the above properties for examples, in order to avoid textual routine, the following known results are used.

\begin{proposition} \cite{klm}. Every $\omega$-categorical, $\omega$-stable structure over a language with just finitely many function symbols is smoothly approximated.\end{proposition}

\begin{proposition} \cite{klm}.  If $\mathcal{M}$ is smoothly approximated, then $Th(\mathcal{M})$ is not finitely
	axiomatisable. \end{proposition}

\emph{Remark.} Smoothly approximable structures are pseudofinite, but the converse is not always true. 

In paper \cite{kkbm}, the smooth approximability and pseudofiniteness of the theory of $T$ abelian groups of exponent of a prime number $p$ were studied.

\begin{theorem} \cite{PM}. Let $I$ be an index set (either finite or infinite). If
	$(M_i)_{i\in I}$ are pseudofinite $L$-structures then $\prod_{i\in I} M_i$
	is pseudofinite. \end{theorem}

\smallskip
The proof leverages classical results on products of first-order structures, particularly those by Feferman and Vaught, to demonstrate that pseudofiniteness is preserved under direct products. This result is significant as it extends our understanding of pseudofinite structures and their behavior under product operations.

\section{Overview on Pseudofiniteness of Abelian Groups}
J. Ax proved a beautiful purely algebraic characterisation for pseudofinite fields. While no such characterisation exists for pseudofinite groups, there is a tight correspondence between pseudofinite fields and simple pseudofinite groups, J. Wilson proved that a simple pseudofinite group is elementarily equivalent to a (twisted) Chevalley group over a pseudofinite field. 

It is natural to turn our attention to the Szmielew's invariants.

Denote by $P$ the set of primes. Let $\mathcal{A}$ be an abelian group and $p \in P$. For every $k\in\omega$ we define a subgroup $p^k\mathcal{A} = \{p^ka | a \in \mathcal{A}\}$. It is easy to see that $p^{k+1}\mathcal{A} \subseteq p^k\mathcal{A}$, and $p^k\mathcal{A}/p^{k+1}\mathcal{A}$ is a group of period $p$; therefore, it defines the structure of a vector space over the field $\mathbb{F}_p$ of $p$ elements and the notion of dimension over the field $\mathbb{F}_p$. If $p \in P$ and $p\mathcal{A} = \{0\}$ then $dim\mathcal{A}$ denotes the dimension of the group $\mathcal{A}$, considered
as a vector space over a field with $p$ elements. We now define the \textit{Szmielew invariants} \cite{SW} of group $\mathcal{A}$. 

For an abelian group $\mathcal{A}$, we introduce the first series of invariants $\alpha_{p,k}(\mathcal{A})$. The key role here is played by the notion of $p$-layer, $\mathcal{A}[p] = \{a \in \mathcal{A} | pa = 0\}$. In other words, the $p$-layer consists of elements of order $p$ and the zero element of the group $\mathcal{A}$. As above, the structure of a vector space over the field $\mathbb{F}_p$ and the notion of the dimension of $\mathcal{A}[p]$ over $\mathbb{F}_p$ are defined on $\mathcal{A}[p]$. For $p\in P$ and $k\in\omega\setminus\{0\}$ we put

$$
\alpha_{p,k}(A)
=
\min\left\{
\dim_{\mathbb{F}_p}
\left(
(p^{k-1}A)[p]/(p^kA)[p]
\right),
\omega
\right\}.
$$

Let us introduce the second series of invariants 
$$
\beta_p(A)
=
\min\left\{
\inf_{k\geq1}
\dim_{\mathbb{F}_p}
\left((p^{k-1}A)[p]\right),
\omega
\right\}.
$$

Let us introduce the third series of invariants  $\gamma_{p}(\mathcal{A})$. We set 

$$
\gamma_p(A)
=
\min\left\{
\inf_{k\geq1}
\dim_{\mathbb{F}_p}
\left(
(A/A[p^{k-1}])
/
p(A/A[p^{k-1}])
\right),
\omega
\right\}.
$$

The Szmielew invariants defined above take their values in the set $\omega  \cup \{\infty\}$.

\begin{center}
	$\varepsilon(\mathcal{A})\in \{0,1\}$, and $\varepsilon(\mathcal{A})=0 \Leftrightarrow (m\mathcal{A}=0$ for some $m\in\omega\setminus\{0\}).$
\end{center}

It is known [\cite{SW}, Theorem 8.4.10] that two abelian groups are elementarily
equivalent if and only if they have the same Szmielew invariants.

We denote by $\mathbb{Q}$ the additive group of rational numbers, $\mathbb{Z}_{p^k}$ -- the cyclic
group of the order $p^k$, $\mathbb{Z}_{p^{\infty}}$ -- the quasi-cyclic group of all complex roots of
1 of degrees $p^k$ for all $k \geq 1$, $R_p$ -- the group of irreducible fractions with
denominators which are mutually prime with $p$. The groups $\mathbb{Q}, \mathbb{Z}_{p^k}, R_p,
\mathbb{Z}_{p^{\infty}}$ are called \textit{basic}. Below the notations of these groups will be identified
with their universes.

Since abelian groups with the same Szmielew invariants have the same theories,
any abelian group $\mathcal{A}$ is elementarily equivalent to a group

\begin{equation}
	\label{trivial}
	\bigoplus_{p,k} \mathbb{Z}_{p^k}^{(\alpha_{p,k})} \oplus \bigoplus_{p} \mathbb{Z}_{p^{\infty}}^{(\beta_{p})} \oplus \bigoplus_{p} R_{p}^{(\gamma_{p})} \oplus \mathbb{Q}^{(\varepsilon)}
\end{equation}

Thus, any theory of an abelian group has a model being a direct sum
of basic groups. The groups of form \ref{trivial} are called \textit{standard}.

In fact, Yu. L. Ershov \cite{eyl} axiomatized pseudofinite abelian groups in terms of Szmielew invariants and proved their solvability. Later, independently, S. Basarab \cite{SB} proved that an abelian group is pseudofinite if and only if the numbers of $p$-Pr?fer groups and of $p$-adics occurring
in a saturated model are the same for every prime $p$.

We recall that before introducing the modern form of the Szmielew invariants these invariants were originally expressed through four classical families of invariants: $U(p,n;\mathcal{A})$, $D(p,n;\mathcal{A})$, $Tf(p,n;\mathcal{A})$, and $Exp(p,n;\mathcal{A})$. Let $\mathcal{A}$ be an abelian group, let $p$ be a prime number, and let $n\in\omega$. We put $p^n\mathcal{A}=\{p^na \mid a\in \mathcal{A}\}$ and $(p^n\mathcal{A})[p]=p^n\mathcal{A}\cap \mathcal{A}[p]$. The classical forms are defined by $$U(p,n;\mathcal{A}) = \left| (p^n\mathcal{A})[p] / (p^{n+1}\mathcal{A})[p] \right|,$$ $$D(p,n;\mathcal{A}) = \left|(p^n\mathcal{A})[p]\right|,$$ $$Tf(p,n;\mathcal{A}) = \left| p^n\mathcal{A} / p^{n+1}\mathcal{A} \right|,$$ and $$Exp(p,n;\mathcal{A}) = \left|p^n\mathcal{A}\right|.$$ Thus, the four types of Szmielew invariants originally appeared in the forms $U$, $D$, $Tf$, and $Exp$, whereas the invariants $\alpha_{p,k}$, $\beta_p$, $\gamma_p$, and $\varepsilon$ used below provide an equivalent reformulation of the same elementary information.

\begin{theorem} \textit{\cite{WH}(Ershov [1963], Basarab [1975])}.  
	{\sl Let $\varphi$ be a sentence in the first-order language of abelian groups.  
		
		i) $\varphi$ is true in some finite abelian group if and only if $\varphi$ is true in some abelian group $\mathcal{A}$ such that $D(p,n;\mathcal{A}) = Tf(p,n;\mathcal{A})$ for all $p$ and $n$.
		
		ii) $\varphi$ is true in some abelian torsion group if and only if the same holds with $=$ replaced by $\geq$. 
		
		Hence in both cases it is decidable whether or not $\varphi$ has the stated property.} \end{theorem}

Recall that an abelian group $\mathcal{A}$ is a torsion (or periodic) group if every element $a \in \mathcal{A}$ has a finite order.

More general conditions for pseudofiniteness of abelian groups are given by In.I. Pavlyuk and S.V. Sudoplatov \cite{PS}.

\begin{theorem} \cite{PS}. For any theory $T$ of abelian groups the following conditions are equivalent:
	
	(1) $T$ is pseudofinite;
	
	(2) $T$ has some infinite $\alpha_{p,n}$, or some $\beta_{p} = \gamma_{p} = \omega$, or $\varepsilon = 1$, moreover, for all nonzero values $\beta_{p}$ and $\gamma_{p}$, $\beta_{p} = \gamma_{p} = \omega$;
	
	(3) $T$ has infinite models, and all nonzero values $\beta_{p}$ and $\gamma_{p}$ imply $\beta_{p} = \gamma_{p} = \omega$.
\end{theorem}

\section{On theories of some Abelian groups}

We denote $G_\sigma=\bigoplus_{p\in\mathbb{P}}\mathbb{Z}/p\mathbb{Z}$ and $G_\pi=\prod_{p\in\mathbb{P}}\mathbb{Z}/p\mathbb{Z}$, where $\mathbb{P}$ is the set of prime numbers, $\mathbb{Z}/p\mathbb{Z}=\langle\{0,1,\ldots,p-1\}+,0,\rangle$ 
is the cyclic group of order $p$ in additive notation. We assume that the prime numbers are numbered in ascending order, i.e. $\mathbb{P}=\{p_0,p_1,..\}$, where $p_0=2$, $p_1=3$, etc.
We can assume that the groups $G_\sigma$ and $G_\pi$ consist of $\omega$-sequences $(a_0, a_1, \ldots)$ of natural numbers with $0 \leq a_i\leq p_i$. The addition is carried out coordinate-wise: if $a = (a_0, a_1, \ldots), b = (b_0, b_1, \ldots )$ and $c = (c_0, c_1, \ldots)$, then $a+b = c$ means that $a_i+b_i\equiv c_i
$ mod $p_i$.

What's the difference between the groups $G_\sigma$ and $G_\pi$? They differ in that in the $\omega$-sequences of $G_\sigma$, only a finite number of coordinates are nonzero, while for elements of $G_\pi$, there is no restriction. Clearly, $G_\sigma < G_\pi$ (here, the $<$ sign denotes the relation "being a subgroup"). Note also that $G_\sigma$ is countable, while $G_\pi$ has the cardinality of the continuum.

Consider the divisibility relation by $p_i$. It is expressed by the formula $D_i(x)\Leftrightarrow\exists y (p_iy=x)$(in both groups). It is easy to see that 
$a=(a_1,a_2,...)$ is divisible by $p_i$ if and only if $a_i=0$; necessity is obvious, and sufficiency follows from the following simple fact: if $p_i \neq p\in\mathbb{P}$, every element of $\mathbb{Z}/p\mathbb{Z}$ is divisible by $p_i$.

Consider the equivalence relation $\sim_i$ for $\omega$-sequences, i.e., in our groups: if $a=(a_0, a_1, ...)$, $b=(b_0, b_1, ...)$\, then we put we put $a\sim_i b$ if $a_i=b_i$.. It is clear that this is an equivalence relation and it is formulaic: $a_i \sim b_i \Leftrightarrow D_i(a-b)$ (in both groups).

Since any intersection of equivalences is again an equivalence, we can consider the equivalence $\sim$, obtained as the intersection of all relations $\sim_i$, $i\in\omega$. This relation is expressed not by a formula, but by a type of first-order logic: it is expressed using the connective $\bigwedge$, which transforms the type into a formula (of higher-order logic): $x\sim y
\quad\Longleftrightarrow\quad
\bigwedge_{i\in\omega} x\sim_i y.$
The number of distinct $\sim$-classes is equal to the number of elements of the group $G_\pi$, i.e., a continuum. Each $\sim$-class contains a unique element of the group $G_\pi$.

Let's consider some 1-types over $G_\sigma$. To do this, we choose any $\omega$-sequence $a = (a_0, a_1, \ldots ) \in G_\pi\setminus{G_\sigma}$. Since $a\notin G_\sigma$, to obtain a type over $G_\sigma$, we consider $a^i=(a_0, a_1,  \ldots, a_i,0,0,...)\in G_\sigma$. Now consider the 1-type $\{x\sim_i a^i\}_{i\in\omega}$ over $G\sigma$. This is indeed a type over $G_\sigma$, and any finite subtype of it is realized by an element $a^i\in G_\sigma$ for sufficiently large $i\in\omega$. We denote this type by $p_a (x)$. Note in passing that the type $p_a (x)$ is realized in $G_\pi$ by precisely the element $a$. Also note that the type $p_a (x)$ "says" that $x\sim a$.
Therefore, if $a$ and $b$ are distinct elements of $G_\pi$, then $a\nsim b$ and the types $p_a (x)$, $p_b (x)$ are distinct, i.e., the set of formulas $p_a (x)\cup p_b (x) $ is incompatible.
Consider the set of types $\{p_a (x):a\in G_\pi\setminus G_\sigma\}$. This set has cardinality $c$, the cardinality of the continuum. There exists an elementary $c^+$-saturated extension $\textbf{G}$ of the model $G_\sigma$ where all these types are realized.

\textbf{Question 1}. Why does it exist? The answer is given by Lemma 5.4.1 from \cite{CK}, take $\alpha=c$.

We denote the set of all realizations of our types in $\textbf{G}$ by $C$. The cardinality of the set $G_\sigma \cup C$ is $c$, so we add an auxiliary set $D\subseteq\textbf{G}$ of cardinality $c^+$.
Thus, we have a subset $G_\sigma \cup C \cup D$ of cardinality $c^+$ in $\textbf{G}$. By Theorem 3.1.6 from \cite{CK}, we find an elementary submodel $G \prec \textbf{G}$ of cardinality $c^+$ that contains the set $G_\sigma \cup C \cup D$.

Furthermore, since $G \prec \textbf{G}$ and $G_\sigma \prec \textbf{G}$, by Proposition 3.1.1 (iv) of \cite{CK}, we have $G_\sigma \prec G$. To summarize, we have obtained an elementary extension $G_\sigma$ of cardinality $c^+$, where all types $\{p_a (x):a\in G_\pi\setminus G_\sigma\}$ are realized.

Now we show that $G_\pi$ is isomorphically embedded in $G$ (over $G_\pi$). This can be done by transfinite induction. We enumerate the elements of $G_\pi\setminus G_\sigma = \{a(i):i \in c\}$. We embed by induction $a(0)$ maps to any element of $G$ realizing $p_{a(i)}(x)$. If all $\{a(i):i\in j\}$ are already mapped, then the image of $a(i)$ in $G$ is defined as follows: if $a(j)$ is expressible through the elements of $G \cup \{a(i):i \in j\}$, then we use this expression to define its image (if we replace all the elements in this expression with their images, then the resulting expression expresses precisely the image of $a(i)$); otherwise, we take as the image any element of $G$ that realizes $p_{a(i)}(x)$.\\
To summarize once again: we have obtained an elementary extension $G$ of the group $G_\sigma$ of cardinality $c^+$, containing $G_\pi$.

Since there is a continuum of $\sim$-classes and the cardinality of $G$ is $c^+$
, some $\sim$-class containing $a\in G_\pi$ will have at least $c^+$ elements. We denote this class by $C_a$.
The shift of this class $C_a - a$ falls entirely into $C_0$, i.e., into the $\sim$-class of zero. But $C_0$ forms a subgroup of $G$. All this is a consequence of the following properties:
$a\sim b \implies-a\sim -b$;
$a\sim b \land c\sim d \implies a+c \sim b+d$.
Furthermore, all elements of $C_0$ except $0$ are torsion-free and divisible by any number, since they satisfy all $D_i, i\in\omega$. Further, we note that for any $a\in G_\pi$, $C_a=a+C_0$. This means that $G=G_\pi\oplus C_0$. But we know that the torsion-free
divisible abelian group of power $c^+$ is ${Q}^{c^+}$.\\
$\textbf{The final result}$: $G=G_\pi\oplus {Q}^{c^+}$.

In exactly the same way (even more easily), we can prove that any elementary cardinality extension $c^+$ of a group $G_\pi$ has the form $G_\pi\oplus {Q}^{c^+}$. This yields (again, by Proposition
3.1.1 (iv) of \cite{CK})

\begin{theorem}
	$G_\sigma \prec G_\pi \prec G_\pi\oplus {Q}^{c^+}$, for any cardinal $\alpha >0$.
\end{theorem}

In exactly the same way, we obtain

\begin{theorem}
	$G_\pi\oplus {Q}^{\alpha} \prec G_\pi\oplus {Q}^{\beta}$, for any cardinal $\alpha < \beta$.
\end{theorem}

That is, it turns out
that not only are the theories of these groups equal, but one of them is elementarily embedded in
the other.

\section{Szmielew invariants and elementary extensions of $G_\sigma$}
Since every element of $G_\sigma$ has only finitely many nonzero coordinates, every element has finite order. Hence $G_\sigma$ is a torsion group. However, $G_\sigma$ is not a group of bounded exponent.

\begin{proposition}
	The group $G_\sigma=\bigoplus_{i\in\omega}\mathbb{Z}/p_i\mathbb{Z}$ is not of bounded exponent.
\end{proposition}

\begin{proof}
	Recall that an abelian group $G$ is of bounded exponent if there exists an integer
	$m\ge 1$ such that $mg=0$ for all $g\in G$.
	
	Let $n\ge 1$ be arbitrary. Since $n$ has only finitely many prime divisors, we can choose
	an index $j$ such that $p_j\nmid n$.
	
	Consider the element
	$$
	e_j=(0,\dots,0,1,0,\dots)\in G_\sigma,
	$$
	where $1\in \mathbb{Z}/p_j\mathbb{Z}$ is the $j$-th coordinate and all
	other coordinates are $0$. It is easy to see that this element belongs to the direct sum.
	
	The element $e_j$ has order $p_j$, hence $\operatorname{ord}(e_j)=p_j\nmid n$. Equivalently,
	its $j$-th coordinate in $n e_j$ is
	$$
	n\in \mathbb{Z}/p_j\mathbb{Z},
	$$
	which is nonzero because $p_j\nmid n$. Therefore
	$$
	n e_j\neq 0.
	$$
	
	Since $n\ge 1$ was arbitrary, $G_\sigma$ is not of bounded exponent.
\end{proof}

Since $G_\sigma$ is a group of unbounded exponent, by Lemma A 2.4 $\cite{WH}$  the group $G_\sigma$ is elementarily equivalent to the direct sum $G_\sigma \oplus \mathbb{Q}^k$, where $k\in\omega$. Therefore, arises the question of elementary equivalence of $G_\sigma$ in the context of abelian groups. 

\begin{proposition}
	The Szmielew's invariants of $G_\sigma$ are given by the following formulas:
	\item (1) for every prime $p$, $\alpha_{p,1}(G_\sigma)=1$; 
	\item (2) for every prime $p$ and every $k\geq2$, $\alpha_{p,k}(G_\sigma)=0$;
	\item (3) for every prime number $p$, $\beta_p (G_\sigma)=\gamma_p(G_\sigma)=0$;
	\item (4) $\varepsilon(G_\sigma)=1$. 
\end{proposition}

\begin{proof}
	Fix a prime number $p$. Every each prime number ${p_i}$ occurs exactly once in the group $G_\sigma$, which implies that each $p$ component of the group is isomorphic to $\mathbb{Z}/p\mathbb{Z}$ for $p\in\{p_i:i\in\omega\}$ and is trivial otherwise. That is, for $k=1$, $(p^{k-1} G_\sigma)[p]=(p^{1-1} G_\sigma)[p]=G_\sigma[p]$ is isomorphic to $\mathbb{Z}/p\mathbb{Z}$ for $p\in\{p_i:i\in\omega\}$ and is equal to 0 otherwise. Hence $dim(G_\sigma[p])=1$ for all $p\in\{p_i:i\in\omega\}$ and $k=1$. For other all cases of $k\geq2$, $p^{k-1} G_\sigma[p]$ is always 0. Therefore $\alpha_{p,1}(G_\sigma)=1$ for every prime $p$ and $\alpha_{p,k}(G_\sigma)=0$ for every $p$ and every $k\geq2$. 
	Since $((p^{k-1}G_\sigma)[p]=0$ for $k\geq2$, we get $\beta_p(G_\sigma)=0$. Further, $\gamma_p(G_\sigma)=0$, because the groups $(G_\sigma/G_\sigma[p^{k}])/p(G_\sigma/G_\sigma[p^k])$ are trivial for every $k$. Proposition 3 shows that $G_\sigma$ is not of bounded exponent, and therefore $\varepsilon(G_\sigma)=1$.
\end{proof}

\begin{corollary}
	The direct sum
	$$
	G_\sigma=\bigoplus_{i\in\omega}\mathbb{Z}/p_i\mathbb{Z}
	$$
	and the direct product
	$$
	G_\pi=\prod_{i\in\omega}\mathbb{Z}/p_i\mathbb{Z}
	$$
	have the same Szmielew invariants. Consequently,
	$$
	G_\sigma\equiv G_\pi.
	$$
\end{corollary}

In the direct sum, each element has only finitely many nonzero coordinates, but these coordinates may have any finite indices from $\omega$. Thus, all components are contained in the direct sum. When calculating the Szmielew invariants for a fixed prime $p$, the $p$-component and the action of multiplication by $p$ on the other components are the same in the direct sum and in the direct product. Therefore, their Szmielew invariants coincide.

We now give a direct compactness argument for constructing such an elementary extension.

\begin{theorem}
	There is an elementary extension
	$$
	G_\sigma\prec G_{\sigma+}
	$$                                                                                                       
	and an element $a_\infty\in G_{\sigma+}$ such that
	\begin{enumerate}
		\item for each $n\in\omega\setminus\{0\}$ there exists an element $y\in G_{\sigma+}$ satisfying the equality
		$$
		n\cdot y=a_\infty;
		$$
		\item for each $m\in\omega\setminus\{0\}$ holds
		$$
		m\cdot a_\infty\neq 0.
		$$
	\end{enumerate}
\end{theorem}

\begin{proof}
	To prove this theorem, we introduce several lemmas.
	\begin{lemma}
		For any natural number $n\in\omega, n\neq0$, there exists an index $k$ such that the subgroup $${G_\sigma}_{>k} = {\bigoplus}_{i>k} \mathbb{Z}/p_i \mathbb{Z}$$ is $n$-divisible.
	\end{lemma}
	\begin{proof}
		Let us fix some arbitrary natural number $n$. Since the sequence $p_i$ contains all prime numbers and the number $n$ is the product of a finite number of prime numbers, we can choose $k$ such that for all $i>k$ the prime number $p_i$ does not divide $n$. Since the group $G_\sigma$ is a direct sum of all groups of the form $\mathbb{Z}/p_i \mathbb{Z}$, where $i\in\omega$, we consider an arbitrary group $\mathbb{Z}/p_i \mathbb{Z}$ from this sum. Since $\gcd(n,p_i)$=1, the multiplication of the group $\mathbb{Z}/p_i\mathbb{Z}$ by $n$ is an automorphism. Therefore, every element of the group $\mathbb{Z}/p_i\mathbb{Z}$ is $n$-divisible. Let $x={(x_i)}_{i>k} \in G_{>k}$, then for each coordinate $x_i\neq0$ with the condition $i>k$ one can choose such $y_i\in\mathbb{Z}/p_i\mathbb{Z}$ that the  equality $n{y_i}=x_i$ holds. Setting $y=(y_i)_{i>k}$, we obtain an element $y\in G_{>k}$ satisfying
		$$
		ny=x.
		$$
		Since $x\in G_{>k}$ was arbitrary, it follows that $G_{>k}$ is $n$-divisible.
	\end{proof}
	
	\begin{lemma}
		Every finite subset of the set of formulas
		$$
		\Phi(x)=\{\exists y\,(n\cdot y=x)\mid n\in\omega, n\neq 0\}\cup\{m\cdot x\neq 0\mid m \in\omega, m\neq0 \}
		$$
		is realized in the group $G_\sigma$.
	\end{lemma}

	\begin{proof}
		Let $\Phi_0(x)\subseteq \Phi(x)$ be a finite subset. Then there exist natural numbers
		$$
		n_1,\dots,n_r,\qquad m_1,\dots,m_s
		$$
		such that
		$$
		\Phi_0(x)=\{\exists y\,(n_j\cdot y=x)\mid 1\leq j\leq r\}\cup\{m_\ell\cdot x\neq 0\mid 1\leq \ell\leq s\}.
		$$
		
		Set
		$$
		N=n_1\cdots n_r.
		$$
		By the previous lemma, there exists an index $k$ such that the subgroup
		$$
		G_{>k}=\bigoplus_{i>k}\mathbb{Z}/p_i\mathbb{Z}
		$$
		is $N$-divisible. In particular, it is $n_j$-divisible for every $j=1,\dots,r$.
		
		Now choose a prime number $p_t$ with $t>k$ such that
		$$
		p_t\nmid m_\ell
		\qquad\text{for all }\ell=1,\dots,s.
		$$
		Such a choice is possible because only finitely many primes divide the numbers $m_1,\dots,m_s$, whereas the sequence $(p_i)$ contains all prime numbers.
		
		Let $e\in G_\sigma$ be the element whose only nonzero coordinate lies in the $t$-th component and is equal to $1\in\mathbb{Z}/p_t\mathbb{Z}$. Then $e\in G_{>k}$. Since $G_{>k}$ is $n_j$-divisible for every $j=1,\dots,r$, each formula
		$$
		\exists y\,(n_j\cdot y=x)
		$$
		is satisfied by $x=e$.
		
		On the other hand, since the order of $e$ is $p_t$ and $p_t\nmid m_\ell$ for every $\ell=1,\dots,s$, one has
		$$
		m_\ell\cdot e\neq 0
		\qquad\text{for all }\ell=1,\dots,s.
		$$
		Thus all formulas
		$$
		m_\ell\cdot x\neq 0
		$$
		are also satisfied by $x=e$.
		
		Therefore, the element $e$ realizes the finite set $\Phi_0(x)$. Since $\Phi_0(x)$ was arbitrary, every finite subset of $\Phi(x)$ is realized in the group $G_\sigma$.
	\end{proof}
	Thus, the set of formulas $\Phi(x)$ defines a type over the theory of the group $G_\sigma$. This type describes a nonzero element divisible by every natural number.
	By Lemmas 1 and 2, the type $\Phi(x)$ is finitely realizable in $G_\sigma$. 
	Since $G_\sigma$ itself does not contain a nonzero element divisible by all natural numbers, 
	this type is not realized in $G_\sigma$.
	Therefore, by the compactness theorem, there exist an elementary extension
	$$
	G_\sigma \preceq G_{\sigma+}
	$$
	and an element $a_\infty\in G_{\sigma+}$ that realizes all formulas in $\Phi(x)$.
	
\end{proof}

Since $G_\sigma$ is countable and the language of abelian groups is countable, by the downward L?wenheim--Skolem theorem there exists a countable elementary submodel
$$M\prec G_{\sigma+}$$
such that
$$G_\sigma\cup\{a_\infty\}\subseteq M.$$
Since $G_\sigma\prec G_{\sigma+}$ and $G_\sigma\subseteq M\prec G_{\sigma+}$, it follows that
$$G_\sigma\prec M.$$
Therefore, the elementary extension in the theorem may be chosen countable.

\section{Elementary equivalence and embeddings}

We recall that every abelian group can be naturally viewed as a module over the ring $\mathbb{Z}$. 
Indeed, the group operation provides addition, and the action of integers defines multiplication of elements of the group by integers. 
This endows any abelian group with the structure of a $\mathbb{Z}$-module, and conversely, every $\mathbb{Z}$-module is precisely an abelian group. 
Therefore, all notions from the theory of modules, in particular purity and pure submodules, apply directly to abelian groups.%\footnote{See, for example, \emph{Model Theory}, Encyclopedia of Mathematics and its Applications, Vol.~42, edited by G.~C.~Rota.}

Since $G_\sigma \equiv G_\pi$ by the coincidence of the Szmielew invariants, it remains to show that the embedding
$$
G_\sigma \subseteq G_\pi
$$
is pure. Let $a\in G_\sigma$ and assume that the equation
$$
n y = a
$$
has a solution $y\in G_\pi$. Since $a$ has only finitely many nonzero coordinates, we may set $y_i=0$ for all indices $i$ such that $a_i=0$, and the resulting element $y'\in G_\sigma$ still satisfies
$$
n y' = a.
$$
Hence $G_\sigma$ is a pure subgroup of $G_\pi$. Therefore, by Sabbagh's criterion, from \cite{WH}
$$
G_\sigma \equiv G_\pi
$$
it follows that
$$
G_\sigma \preceq G_\pi.
$$

The group $G_{\sigma+}$ is not embeddable into $G_\pi$. Indeed, by construction, there exists an element $a_\infty\in G_{\sigma+}$ such that
$$
\forall n\in\omega\setminus\{0\}\ \exists y\ (n\cdot y=a_\infty)
$$

and
$$
\forall m\in\omega\setminus\{0\}\ (m\cdot a_\infty\neq 0).
$$
Thus $a_\infty$ is a nonzero element divisible by every natural number. On the other hand, no such element exists in $G_\pi$: if $x=(x_i)_{i\in\omega}\in G_\pi$ is divisible by every prime $p_i$, then its $i$-th coordinate must be equal to $0$ for every $i$, hence $x=0$. Therefore the type of complete divisibility is not realized in $G_\pi$, and so $G_{\sigma+}$ cannot be embedded into $G_\pi$.

In general, the non-embeddability of $G_\pi$ into an elementary extension $G_{\sigma+}$ does not hold. Indeed, for sufficiently large elementary extensions of $G_\sigma$, the group $G_\pi$ can be embedded into $G_{\sigma+}$. On the other hand, if $G_{\sigma+}$ is chosen countable, then such an embedding is impossible for cardinality reasons, since $|G_\pi|=2^{\aleph_0}$.

All the structures $G_\sigma$, $G_\pi$, and $G_{\sigma+}$ admit embeddings into a sufficiently large elementary extension of the direct product constructed in Section 3. 
Indeed, by the construction of Section 3, there exists an elementary extension of $G_\pi$ of sufficiently large cardinality which contains copies of these groups. 
Since $G_\sigma \preceq G_\pi$, it follows that $G_\sigma$ is naturally embedded into this extension. 
The group $G_{\sigma+}$, being an elementary extension of $G_\sigma$, can also be embedded into the same structure by universality of sufficiently saturated models. 
Thus all groups under consideration can be realized inside a common elementary extension of the direct product.

$$
\begin{CD}
	G_{\sigma} @>{\prec}>> G_{\pi} \\
	@V{\prec}VV @VV{\prec}V \\
	G_{\sigma +} @>{\prec}>>  G
\end{CD}
$$

\section{Conclusion}

The natural inclusion $G_\sigma\subseteq G_\pi$ is elementary.
Thus, although $G_\sigma$ is a countable torsion group and
$G_\pi$ has the cardinality of the continuum and contains elements
of infinite order, the two groups have the same first-order theory.
The calculation of their Szmielew invariants and the purity of the
inclusion provide an algebraic proof of this elementary embedding.

The construction of $G_{\sigma+}$ shows that a countable elementary
extension of $G_\sigma$ can contain an element of infinite order
divisible by every positive integer. Such an extension cannot be
embedded into $G_\pi$, since $G_\pi$ contains no nonzero element
divisible by all positive integers. Conversely, $G_\pi$ cannot be
embedded into a countable $G_{\sigma+}$ for cardinality reasons.
Hence the groups considered illustrate that elementary equivalence
does not imply embeddability in either direction.

In a Corollary 3.2. of \cite{HR} it is noted that every abelian group is a direct summmand of a pseudofinite group. Taking into account Theorem 3.1 of \cite{HP} that any pseudofinite group has an infinite abelian subgroup, a natural question arises:

\smallskip
\textit{\textbf{Problem.}} \textit{Let $G=A\times B$ be some group, where $A$ is a (possibly pseudofinite) Abelian group and $B$ is some group. When multiplying which group $B$ by an Abelian group $A$, the group $G$ will be pseudofinite?}

\section{Acknowledgments}

The authors thanks the participants of the seminar on model theory named after Academician A.D. Taimanov (Astana).

\end{document}